\documentclass[11pt]{article}
\usepackage[a4paper,margin=28mm]{geometry}
\usepackage{amsmath,amssymb,amsthm}
\usepackage[hidelinks]{hyperref}
\newtheorem{theorem}{Theorem}[section]
\newtheorem{lemma}[theorem]{Lemma}
\newtheorem{proposition}[theorem]{Proposition}
\newtheorem{corollary}[theorem]{Corollary}
\theoremstyle{remark}

\newcommand{\R}{\mathbb R}
\newcommand{\osc}{\operatorname{osc}}
\newcommand{\dist}{\operatorname{dist}}
\newcommand{\dH}{\dim_{\mathrm H}}
\newcommand{\dB}{\overline{\dim}_{\mathrm B}}
\newcommand{\Fh}{\mathcal F_h(\kappa)}
\newcommand{\RL}{I_{0+}^{\sigma}}

\title{Level sets under two-sided H\"older oscillation\\ and Riemann--Liouville integration}
\author{Long Tian\\[3pt]
  \small School of Mathematics and Statistics\\
  \small Nanjing University of Science and Technology\\
  \small \href{mailto:tianlong19850812@163.com}{\texttt{tianlong19850812@163.com}}}
\hypersetup{pdfauthor={Long Tian},pdftitle={Level sets under two-sided Holder oscillation and Riemann-Liouville integration}}
\date{}
\begin{document}
\maketitle
\begin{abstract}
Let $0<h<1$ and suppose that a real function $f$ on $[0,1]$ has oscillation between $\kappa |I|^h$ and $|I|^h$ on every interval $I$. For every $0<\sigma<1$, each nonempty level set of its left Riemann--Liouville integral has upper box dimension at most $1-c_h\kappa^{1/h}$. For every sufficiently small $\kappa$, an input in the same class has an integral whose zero set is a Cantor set of Hausdorff dimension at least $1-C_h\kappa^{1/h}$. Both constants and the threshold for $\kappa$ depend only on $h$. A second-difference estimate controls the critical order $h+\sigma=1$. For a single input the zero set can have dimension arbitrarily close to one at a prescribed order and consist of the origin at every larger order. The original function has the same order of extremal dimension deficit. We also obtain sharp small-amplitude estimates under logarithmic losses of oscillation and bounds for the set of heights supporting large fibers.
\end{abstract}

\section{Introduction and main results}
A H\"older modulus limits the vertical range of a function on a short interval. A lower bound on oscillation forces the function to leave any prescribed level somewhere in that interval. The quantitative question is how much of the interval can still be occupied by the level set. This question differs from estimating the dimension of the graph, since a fixed horizontal section can be exceptional.

For $0<h<1$ and $0<\kappa\le1$, let $\Fh$ consist of all real continuous functions on $[0,1]$ such that
\begin{equation}\label{eq:class}
 \kappa |I|^h\le\osc_I f:=\sup_I f-\inf_I f\le |I|^h
\end{equation}
for every nondegenerate closed subinterval $I$. Bounds with constants $m,M$ reduce to this convention by dividing the function and its level by $M$, with $\kappa=m/M$. Write $Z_f(y)=\{x:f(x)=y\}$ and $B_f(y,\epsilon)=\{x:|f(x)-y|\le\epsilon\}$. Length on the line is Lebesgue measure. The symbol $\dB$ denotes upper box dimension, defined using the least number $N_r$ of intervals of length $r$ needed for a cover. We write $[w]_{C^b}=\sup_{x\ne z}|w(x)-w(z)|/|x-z|^b$. All level sets are taken in $[0,1]$ unless an interval is specified.

The main question concerns the zero set of the left Riemann--Liouville integral of $f$. Although \eqref{eq:class} forces $f$ to move away from any given height on each interval, the integral on that interval also depends on all preceding values of $f$. Theorem~\ref{th:rlmain} quantifies the resulting restriction on each level set and determines its optimal order at height zero. Theorem~\ref{th:direct} gives the corresponding estimate before integration.

Throughout, $X\lesssim_{a,b}Y$ means $X\le C_{a,b}Y$ with a positive constant depending only on the displayed parameters. A two-sided comparison is denoted by $\asymp$. Logarithms are natural unless a base is specified. Estimates in $\kappa$ concern sufficiently small positive $\kappa$, so the extremal classes under consideration are nonempty.

\subsection*{Zero level sets}

\begin{theorem}[Zero level set of $f$]\label{th:direct}
Let $0<h<1$, $0<\kappa\le1$, and let $f\in\Fh$ as in \eqref{eq:class}.
If its zero level set $Z_f(0)=\{x\in[0,1]:f(x)=0\}$ is nonempty, then
\[
 \dH Z_f(0)\le\dB Z_f(0)
 \le \frac{\log 2}{\log(2/(1-p_\kappa))}
 \le 1-p_\kappa<1,\qquad
 p_\kappa=2^{-1-2/h}\kappa^{1/h}.
\]
The same upper bound holds for every nonempty $Z_f(y)$, since $f-y\in\Fh$.

There exist $C_h>0$ and $\kappa_0(h)>0$ such that for each
$0<\kappa\le\kappa_0(h)$ there is a function $f_\kappa\in\Fh$ with
\[
 1-C_h\kappa^{1/h}\le\dH Z_{f_\kappa}(0)=\dB Z_{f_\kappa}(0).
\]
Consequently, for either $\dim_*=\dH$ or $\dim_*=\dB$ and for this range of $\kappa$,
\[
 1-C_h\kappa^{1/h}\le
 \sup_{\substack{f\in\Fh\\Z_f(0)\ne\varnothing}}\dim_* Z_f(0)
 \le 1-2^{-1-2/h}\kappa^{1/h}.
\]
\end{theorem}

\paragraph{Porosity and Theorem~\ref{th:direct}.}
Every interval $I$ contains a subinterval of length $p_\kappa |I|$ disjoint from $Z_f(y)$.
The resulting dimension deficit of at least $c_h\kappa^{1/h}$ follows from classical dimension estimates for uniformly porous sets \cite[Theorem~2.1 and the remarks following it]{KoskelaRohde}. Salli's one-dimensional extremal result already identifies a central Cantor set for a prescribed geometric porosity \cite[Remark~3.8.2(1)]{Salli}. Lemma~\ref{lem:delete} gives the displayed constant for the interval deletion used here. To realize the matching order in the function class, Section~\ref{sec:direct} fills the gaps of a central Cantor set with scaled Takagi--Landsberg functions. This makes the Cantor set the exact zero set and enforces \eqref{eq:class} on every interval, including intervals contained in a single gap.

For $\sigma>0$ let $H=h+\sigma$ and define the left Riemann--Liouville integral by
\[
 (\RL f)(x)=\frac{1}{\Gamma(\sigma)}
     \int_0^x (x-t)^{\sigma-1}f(t)\,dt,\qquad 0\le x\le 1 .
\]
For $\dim_*=\dH$ or $\dim_*=\dB$, define the extremal zero-level dimension
\[
 D_*(h,\sigma,\kappa)=\sup_{f\in\Fh}\dim_* Z_{\RL f}(0)
\]
whenever the class is nonempty.

\begin{theorem}[Zero level set of the Riemann--Liouville integral]\label{th:rlmain}
For each $0<h<1$ there are $c_h,C_h,\kappa_h>0$ with the following
properties simultaneously for all $0<\sigma<1$. For every
$0<\kappa\le1$ and every $f\in\Fh$, the zero level set of $u=\RL f$
satisfies
\begin{equation}\label{eq:uniformzeroupper}
 \dH\{x\in[0,1]:u(x)=0\}
 \le\dB\{x\in[0,1]:u(x)=0\}
 \le 1-c_h\kappa^{1/h}<1 .
\end{equation}
The same upper bound holds for each nonempty $Z_u(y)$, with the same $c_h$.
For every $0<\kappa\le\kappa_h$ there is an input
$f_{h,\sigma,\kappa}\in\Fh$ whose integral $u$ has a central Cantor set as its exact zero set and satisfies
\begin{equation}\label{eq:uniformzerolower}
 1-C_h\kappa^{1/h}\le \dH Z_u(0)=\dB Z_u(0).
\end{equation}
Consequently, for both choices of dimension,
\begin{equation}\label{eq:extremal}
 c_h\kappa^{1/h}\le 1-D_*(h,\sigma,\kappa)
 \le C_h\kappa^{1/h}
 \qquad(0<\kappa\le\kappa_h,\ 0<\sigma<1).
\end{equation}
\end{theorem}

\paragraph{Sharpness and the leading coefficient.}
The constants in \eqref{eq:extremal} and the threshold $\kappa_h$ depend only on $h$.
In particular the power $1/h$ is sharp at the critical order $\sigma=1-h$ as well as on either side of it. For example, taking logarithms in \eqref{eq:extremal} gives
\[
 \lim_{\kappa\downarrow0}\sup_{0<\sigma<1}
 \left|\frac{\log(1-D_*(h,\sigma,\kappa))}{\log\kappa}-\frac1h\right|=0 .
\]
Even at a fixed $\sigma$, the existence and value of the full-class limit
$\lim_{\kappa\downarrow0}(1-D_*(h,\sigma,\kappa))/\kappa^{1/h}$
remain undetermined. For the middle-$p$ Cantor family, Lemma~\ref{lem:gapfraction}
computes the exact guaranteed fraction of an interval that lies in a single gap as $p/(1+2p)$.
At a common prescribed $\kappa$, replacing the coarse bound $p/16$ by this fraction
reduces the leading term of the example's deficit by the factor $1/16$
(Corollary~\ref{cor:rlcalibration}). The Cantor parameter can be chosen
independently of $\sigma$, although the input realizing it depends on the order.
Corollary~\ref{cor:jump} describes the effect of changing the order while keeping that input fixed.

\paragraph{The fixed-level estimate and earlier work.}
Carbotti and Comi \cite[Proposition~2.18]{Carbotti} describe the three regularity regimes for fractional integration of zero-trace H\"older functions. For equal upper and lower oscillation exponents, Tian and Liang \cite[Corollary~1.4]{Tian} obtain the graph box dimension $\max(1,2-h-\sigma)$. Liu and Liang \cite{LiuLiang} study graph dimensions of fractional integrals of regular monofractal functions. A prescribed horizontal section requires a separate estimate. For example, in the subcritical range the Cantor zero sets in \eqref{eq:uniformzerolower} have dimension greater than $1-h-\sigma$ for all sufficiently small $\kappa$.

The proof of \eqref{eq:uniformzeroupper} transfers oscillation of the input to a quantitative estimate for holes in each level set of its integral. Section~\ref{sec:rlupper} bounds the second differences of $I_{0+}^\sigma(f-f(0))$ by $C_h r^{h+\sigma}$. At $h+\sigma=1$ this controls deviations from affine interpolation on an interval, including the case of equal endpoint values. Estimates for the local Marchaud derivative and for its history then yield the weighted inequality \eqref{eq:rlshell}. The resulting covering argument, Lemma~\ref{lem:whitmean}, is a finite-scale estimate related to classical mean porosity \cite{KoskelaRohde,BeliaevSmirnov,Shmerkin}. Section~\ref{sec:frac} constructs the matching zero set and proves that the inverse fractional derivative satisfies both inequalities in \eqref{eq:class} uniformly in the order.

\subsection*{Logarithmic losses and exceptional heights}

The next theorem describes how the size of a level set changes when the lower bound in \eqref{eq:class} weakens at small scales. Write $L(r)=\log(e/r)$ for $0<r\le1$. Fix $0<h<1$ and $\beta>0$.
Let $\mathcal A_{h,\beta}(\kappa)$ consist of continuous functions on
$[0,1]$ for which every interval $I$ of positive length satisfies
\begin{equation}\label{eq:logclass}
 \kappa |I|^h L(|I|)^{-\beta}\le \osc_I f\le |I|^h .
\end{equation}
For $0<a\le1$ and $v>1$, put $G_a(v)=v^{1-a}$ if $a<1$ and
$G_1(v)=\log v$. Denote the largest band length by
$Q_f(\epsilon)=\sup_{y\in\R}|B_f(y,\epsilon)|$.

\begin{theorem}[Logarithmic loss in the lower oscillation bound]\label{th:log}
Put $a=\beta/h$.
\begin{enumerate}
\item If $0<a\le1$ and $f\in\mathcal A_{h,\beta}(\kappa)$,
then every level set has Lebesgue measure zero. Uniformly in $f$,
\begin{equation}\label{eq:lograte}
 Q_f(\epsilon)\le
 \exp\!\left[-c_{h,\beta}\kappa^{1/h}G_a\big(\log(1/\epsilon)\big)\right]
 \quad (0<\epsilon<\epsilon_0(h,\beta,\kappa)).
\end{equation}
For all sufficiently small $\kappa>0$,
\begin{equation}\label{eq:log_opt}
 c_{h,\beta}\kappa^{1/h}
 \le\inf_{f\in\mathcal A_{h,\beta}(\kappa)}
 \liminf_{\epsilon\downarrow0}
 \frac{-\log Q_f(\epsilon)}{G_a(\log(1/\epsilon))}
 \le C_{h,\beta}\kappa^{1/h}.
\end{equation}
\item For every $a>0$ and all sufficiently small $\kappa>0$ there is an
$f\in\mathcal A_{h,\beta}(\kappa)$ whose zero level set satisfies
\[
 \dH\{x\in[0,1]:f(x)=0\}=\dB\{x\in[0,1]:f(x)=0\}=1 .
\]
If $a>1$, this example also satisfies $|Z_f(0)|>0$.
\end{enumerate}
\end{theorem}

\paragraph{Variable porosity and Theorem~\ref{th:log}.}
At scale $2^{-n}$, the relative length of a hole forced by \eqref{eq:logclass} is at least $c_{h,\beta}\kappa^{1/h}n^{-a}$ for $n\ge1$. The nullity assertion for $a\le1$ follows from the divergence of $\sum_n n^{-a}$ and the generalized mean-porosity criterion of Nieminen \cite[Corollary~3.5]{Nieminen}. His Section~7.1 gives geometric sharpness examples. For the uniform band estimate \eqref{eq:lograte}, Section~\ref{sec:log} deletes intervals disjoint from the entire band $|f-y|\le\epsilon$ down to a scale depending on $\epsilon$, uniformly in $y$. A Cantor construction with deletion fractions $t n^{-a}$ and $t\asymp_{h,\beta}\kappa^{1/h}$ realizes the rate in \eqref{eq:log_opt} in the prescribed function class. The same construction has full dimension for every $a>0$ and positive length precisely when $\prod_n(1-t n^{-a})>0$, that is, when $a>1$.

A separate question is how many heights can support a large level set for the same function. For a continuous function \(f\) on \([0,1]\) and \(0<s<1\), set
\[
 E_s(f)=\{y\in\R:\dH f^{-1}(y)\ge s\},\qquad
 \mathcal E_h(\kappa,s)=\sup_{f\in\Fh}\dH E_s(f).
\]

\begin{theorem}[Dimension of the set of exceptional heights]\label{th:spectrum}
Fix \(0<h<1\) and \(1-h<s<1\). For all sufficiently small
\(\kappa>0\), with the threshold allowed to depend on \(h,s\),
\begin{equation}\label{eq:spectrumerror}
 \frac{1-s}{h}-C_h\kappa^{1/h}
 \ \le\ \mathcal E_h(\kappa,s)\
 \le\ \frac{1-s}{h}.
\end{equation}
In particular \(\lim_{\kappa\downarrow0}\mathcal E_h(\kappa,s)
=(1-s)/h\).
\end{theorem}

\paragraph{The exceptional-height spectrum in Theorem~\ref{th:spectrum}.}
The upper bound in \eqref{eq:spectrumerror} is the one-dimensional case of Esser and Seuret \cite[Theorem~1.4(1)]{Esser} for the full H\"older class. As they observe in Remark~2.2, it also follows from the metric coarea inequality \cite[Theorem~1.1]{EsmayliHajlasz} by giving $[0,1]$ the metric $|x-z|^h$. Esser and Seuret \cite[Theorem~1.5(2)]{Esser} establish sharpness in the full class. Anttila, B\'ar\'any and K\"aenm\"aki \cite{Anttila} study level sets of prevalent H\"older functions. Here the lower bound concerns functions satisfying the prescribed uniform oscillation ratio. Section~\ref{sec:levels} retains large fibers on a Cantor set and extends the function across the gaps with enough oscillation to satisfy \eqref{eq:class}. This yields an error of at most $C_h\kappa^{1/h}$ from the unrestricted upper bound. For unrestricted sets of heights, \eqref{eq:spectrumerror} allows the deficit to be zero at a fixed positive $\kappa$.

\begin{corollary}[A dimension drop for one fixed input]\label{cor:jump}
For every $0<h<1$, $0<\sigma_0<1$ and $0<\kappa\le\kappa_h$
there is a single $f\in\Fh$ such that
\[
 \dH Z_{I_{0+}^{\sigma_0}f}(0)=\dB Z_{I_{0+}^{\sigma_0}f}(0)
 \ge1-C_h\kappa^{1/h},\qquad
 Z_{I_{0+}^{\sigma}f}(0)=\{0\}\quad(\sigma>\sigma_0).
\]
In particular, both zero-set dimensions drop to zero immediately to the
right of $\sigma_0$. The input may depend on $h,\kappa,\sigma_0$.
\end{corollary}
The proof at the end of Section~\ref{sec:frac} uses positivity of the kernel after the first integration.

Section~\ref{sec:direct} proves Theorem~\ref{th:direct}.
Sections~\ref{sec:frac} and~\ref{sec:rlupper} prove Theorem~\ref{th:rlmain}.
Corollaries~\ref{cor:directband} and~\ref{cor:rlband} bound the lengths of small-amplitude bands uniformly over heights.
Sections~\ref{sec:log} and~\ref{sec:levels} prove Theorems~\ref{th:log} and~\ref{th:spectrum}.
Section~\ref{sec:scope} compares fixed level sets with graph dimensions.
Section~\ref{sec:extensions} treats a lower oscillation bound alone and integration orders greater than or equal to one.

\section{Dimension of the zero level set of the original function}\label{sec:direct}

\begin{lemma}[An interval deletion estimate]\label{lem:delete}
Suppose that every sufficiently short closed interval $I$ in a fixed bounded interval contains, in its middle half, an open interval of length at least $p|I|$ disjoint from a compact set $E$, with $0<p<1/2$. Then
\[
 \dB E\le d(p):=\frac{\log2}{\log(2/(1-p))}
\]
for $E$ contained in that bounded interval.
\end{lemma}
\begin{proof}
Start with finitely many intervals shorter than the threshold and remove one such interval from each parent. The two surviving closed intervals have lengths $r_1,r_2$ between $r/4$ and $3r/4$, where $r$ is the parent length. Their total length is at most $(1-p)r$. Concavity at $s=d(p)$ gives $r_1^s+r_2^s\le 2^{1-s}(1-p)^sr^s=r^s$. Stop each branch at the first interval of length at most $\delta$. All branches stop after finitely many generations, uniformly, and each terminal interval has length greater than $\delta/4$ if the initial intervals are longer than $\delta$. Their $s$-powers sum to at most the initial sum. Hence $N_\delta(E)\lesssim \delta^{-s}$.
\end{proof}
The following building block is a Takagi--Landsberg function. Related sharp modulus estimates can be found in Mishura and Schied \cite{Mishura}.
\begin{lemma}\label{lem:tent}
For $0<a<1$, set
\[
 T_a(x)=\sum_{j=0}^{\infty}2^{-ja}\dist(2^jx,\mathbb Z),\qquad x\in[0,1].
\]
There are constants depending only on $a$ such that
\begin{align}
 [T_a]_{C^a}&\le C_a,\qquad
 T_a(x)\asymp_a\dist(x,\{0,1\})^a,\label{eq:tentdistance}\\
 \osc_L(T_a+A)&\ge c_a|L|^a \quad\text{for every interval $L$ and affine function $A$.}\label{eq:tentlinear}
\end{align}
\end{lemma}
\begin{proof}
At distance $r$, summing $2^{-ja}\min(2^jr,1)$ on either side of $2^jr=1$ gives the upper bound. For $d=\min(x,1-x)>0$, select $j\ge0$ with $2^jd\in[1/4,1/2]$. The $j$-th summand is at least $c_ad^a$, and the upper bound follows from the zero endpoint values. On a dyadic interval of length $2^{-n}$ the midpoint value minus the mean of the two endpoint values equals $2^{-na}/2$. Coarser terms and $A$ are affine there, and finer terms vanish at all three test points. Every interval contains a dyadic interval of length at least one quarter of its own length. This proves \eqref{eq:tentlinear}.
\end{proof}

For a compact $K\subset[0,1]$ containing both endpoints, define $U_{K,a}=0$ on $K$ and on a complementary interval $G=(b,b+\ell)$ put
\begin{equation}\label{eq:glue}
 U_{K,a}(x)=\ell^a T_a((x-b)/\ell).
\end{equation}
The zero set is exactly $K$ and $U_{K,a}(x)\asymp_a\dist(x,K)^a$. Its $C^a$ seminorm is bounded independently of $K$. Indeed, for points in different gaps, an intervening endpoint of each gap bounds the two endpoint differences by $C_a|x-y|^a$. Formula \eqref{eq:tentlinear} gives a lower oscillation bound with a constant independent of $K$ on every subinterval of a single gap. Alternating the signs on different gaps preserves these estimates for the absolute value and oscillation.

\begin{proof}[Proof of Theorem \ref{th:direct}]
For $f\in\Fh$, the middle half of any interval of length $r$ contains a point with $|f-y|\ge \kappa(r/2)^h/2$. The upper bound in \eqref{eq:class} gives a one-sided interval inside that middle half of length $2^{-1-2/h}\kappa^{1/h}r$ on which $f\ne y$. Lemma~\ref{lem:delete} gives $\dB Z_f(y)\le d(p_\kappa)$. For $0<p\le1/8$ we have
$-\log(1-p)\ge p$ and $\log(2/(1-p))\le\log(16/7)<1$.
Thus $1-d(p)=-\log(1-p)/\log(2/(1-p))\ge p$.
Since $p_\kappa\le 1/8$, the stated dimension bound follows.

For the converse let $K_p$ be the central Cantor set with relative gap $0<p\le1/2$ at every step and common daughter ratio $\rho=(1-p)/2\in[1/4,1/2)$. Every interval $I$ of length $r$ contains a segment of length $\ge pr/16$ in a complementary gap. If its middle half misses $K_p$, use that half. Otherwise select a point of $K_p$ in the middle half and the first construction interval containing it of length at most $r/4$. Its length is greater than $\rho r/4$ and it lies in $I$. Its central gap works (with its endpoints included by continuity). Thus $U_{K_p,h}$, divided by a constant depending only on $h$, belongs to $\mathcal F_h(c_hp^h)$. The separated two-map construction has Hausdorff and box dimensions $\log 2/\log(1/\rho)=d(p)$. Its level-$n$ intervals have length $\rho^n$ and mass $2^{-n}$ under the equal-weights measure, and an interval of comparable length meets a bounded number of them. Choosing $p=(\kappa/c_h)^{1/h}$ for small $\kappa$ proves the reverse bound.
\end{proof}

\begin{corollary}\label{cor:directband}
There are $c_h,C_h>0$ such that for $f\in\Fh$ and $0<\epsilon<\kappa/C_h$,
\[
 \sup_{y\in\R}|B_f(y,\epsilon)|
 \le (C_h\epsilon/\kappa)^{c_h\kappa^{1/h}/h}.
\]
The order $\kappa^{1/h}$ of the exponent at fixed $h$ is optimal as $\kappa\downarrow0$.
\end{corollary}
\begin{proof}
Set $R=(C_h\epsilon/\kappa)^{1/h}$. For $C_h$ large enough, every interval of length $r>R$ has a point in its middle half with $|f-y|\ge\kappa(r/2)^h/2>2\epsilon$. The H\"older bound gives an open interval in that half of length $p r$, $p=c'_h\kappa^{1/h}$, disjoint from the band. Use the deletion tree of Lemma~\ref{lem:delete} and stop at length at most $R$. Its terminal intervals cover the band and have total length at most $R^{1-d(p)}$ because their $d(p)$-powers sum to at most one. Now $1-d(p)\ge c_h\kappa^{1/h}$.

For the model in Theorem~\ref{th:direct}, the length at level zero is comparable, at fixed $p$, to $\epsilon^{(1-d(p))/h}$. Indeed the $\delta$-neighbourhood of $K_p$ in $[0,1]$ has length comparable to $\delta^{1-d(p)}$. Choose $n$ with $\rho^n\le\delta<\rho^{n-1}$. The neighbourhood contains all generation-$n$ intervals and is covered by their $\delta$-expansions. The lengths are therefore bounded between $2^n\rho^n$ and $2^n(\rho^n+2\delta)$, both comparable to $\delta^{1-d(p)}$. Apply the distance estimate after \eqref{eq:glue} with $\delta$ proportional to $\epsilon^{1/h}$ and choose $p$ proportional to $\kappa^{1/h}$ as in Theorem~\ref{th:direct}.
\end{proof}

\section{Fractional integration and examples with large zero sets}\label{sec:frac}

Fix $0<h<1$, $0<\sigma<1$ and put $H=h+\sigma$.
The first lemma supplies the subcritical first-difference estimate used for the small-amplitude bands in Section~\ref{sec:rlupper}. Proposition~\ref{prop:rlmodel} uses second differences to construct examples throughout the full range of orders.

\begin{lemma}\label{lem:frac}
Assume $H<1$. For $g\in C^h[0,1]$ with $g(0)=0$, put $v=\RL g$ on $[0,1]$ and continue $v$ by zero to the left and by $v(1)$ to the right. Then
$[v]_{C^H(\R)}\le C_{h,\sigma}[g]_{C^h}$ and
$D^\sigma v=g$ on $[0,1]$, where
\[
  D^\sigma W(x)=\frac{\sigma}{\Gamma(1-\sigma)}
     \int_0^\infty\frac{W(x)-W(x-t)}{t^{1+\sigma}}\,dt .
\]
Conversely, for every bounded $W\in C^H(\R)$ vanishing on $(-\infty,0]$,
$f=D^\sigma W$ satisfies $f(0)=0$,
$[f]_{C^h(\R)}\le C_{h,\sigma}[W]_{C^H}$ and
$I_{0+}^{\sigma} f=W$ on $[0,\infty)$.
\end{lemma}
\begin{proof}
Extend $g$ by zero to the left and by $g(1)$ to the right, preserving its seminorm. First calculate its primitive $v_*=I_{0+}^\sigma g$ on the whole half-line and extend by zero on the negative half-line. At $x$ and $x+r$, write the difference as an integral over the past of $x$ and a second integral over $[x,x+r]$, using the zero extension. The signed weights have total integral zero, since
$\int_0^\infty(t^{\sigma-1}-(t+r)^{\sigma-1})dt=r^\sigma/\sigma$.
Subtracting $g(x)$ inside both integrals gives, for all real $x$ and $r>0$,
\begin{align*}
 \Gamma(\sigma)|v_*(x+r)-v_*(x)|
 \le [g]_{C^h}\bigg(&\int_0^\infty
 [t^{\sigma-1}-(t+r)^{\sigma-1}]t^h\,dt\\
 &+\int_0^r(r-t)^{\sigma-1}t^h\,dt\bigg)
 \le C_{h,\sigma}[g]_{C^h}r^H .
\end{align*}
The first integral after scaling has integrable tail $O(t^{H-2})$. Clamping $v_*$ at $1$ preserves the estimate. For the reverse mapping, the difference at two points a distance $r$ apart in the numerator of $D^\sigma W$ is at most $2[W]_{C^H}\min(t^H,r^H)$. Integration gives $C_{h,\sigma}[W]_{C^H}r^h$.

For inversion, write $\widehat V(p)=\int_0^\infty e^{-px}V(x)\,dx$ for $p>0$. For a causal $C^H$ function $V$ of at most polynomial growth, the displayed difference integral has transform $p^\sigma\widehat V(p)$. Indeed, in the double integral with the factor $e^{-px}$, use the $C^H$ bound for $t\le1$ and the polynomial bound for $t>1$. Fubini's theorem and the change of variable $x\mapsto x-t$ then give the multiplier
\[
 \frac{\sigma}{\Gamma(1-\sigma)}\int_0^\infty
 (1-e^{-pt})\frac{dt}{t^{1+\sigma}}=p^\sigma
\]
by integration by parts. Fractional integration has Laplace multiplier $p^{-\sigma}$ by the gamma integral and Fubini's theorem. Uniqueness of the Laplace transform and continuity give $D^\sigma v_*=g$ and $I_{0+}^\sigma D^\sigma W=W$. The former identity is unchanged on $[0,1]$ by the right extension of $v$. At $0$ the integrals vanish.
\end{proof}

\begin{proposition}\label{prop:rlmodel}
Fix \(0<h<1\). There is \(c_*=c_*(h)>0\) such that for every \(0<\sigma<1\) and every \(0<p\le 1/2\) there exists a real function \(f_p\) on \([0,1]\) satisfying \(f_p(0)=0\) and
\[
 c_* p^h |I|^h\le \osc_I f_p\le |I|^h
 \qquad\text{for every nondegenerate interval }I\subset[0,1].
\]
The zero set of \(I_{0+}^{\sigma} f_p\) is exactly the middle-\(p\) Cantor set \(K_p\). Consequently, it has both Hausdorff and upper box dimensions
\[
 d(p)=\frac{\log 2}{\log(2/(1-p))}.
\]
Writing \(u_p=I_{0+}^{\sigma} f_p\), one has
\begin{equation}\label{eq:rlmodeldistance}
 c_h\dist(x,K_p)^H\le u_p(x)\le C_h\dist(x,K_p)^H,
 \qquad H=h+\sigma,\quad x\in[0,1].
\end{equation}
\end{proposition}
\begin{proof}
Put \(H=h+\sigma\), so \(h\le H\le 1+h<2\). In this proof use centered second differences,
\(\Delta_t^2 V(x)=V(x+t)-2V(x)+V(x-t)\). All constants denoted by \(C_h\) or \(c_h>0\) below are independent of \(p,\sigma\).

\paragraph{A primitive with oscillation on every gap.}
Take an even integer \(B\ge 4\), chosen below in terms of \(h\), and set
\[
 \Theta_H(x)=\sum_{j=0}^{\infty}B^{-jH}\sin^2(\pi B^j x),\qquad 0\le x\le 1 .
\]
This function vanishes at the two endpoints and is positive in the interior. The bounds for \(\sin^2\) and its second derivative give
\[
 |\Theta_H(x)|\le C_h \dist(x,\{0,1\})^H,\qquad
 |\Delta_t^2 \Theta_H(x)|\le C_h |t|^H
 \quad (x-t,x+t\in[0,1]).
\]
Indeed, in the first estimate one sums \(C B^{-jH}\min(1,B^{2j}s^2)\) with \(s=\dist(x,\{0,1\})\), and in the second with \(s=|t|\). Splitting at \(B^js=1\) gives the asserted bounds since \(H\ge h\) and \(2-H\ge 1-h\).

For the reverse endpoint bound, let \(d=\dist(x,\{0,1\})>0\) and choose the largest integer \(j\ge0\) with \(B^j d\le1/2\). Then \(1/(2B)< B^j d\le1/2\). Periodicity and symmetry show that the \(j\)-th summand is at least \(B^{-jH}\sin^2(\pi/(2B))\ge c_h d^H\) once \(B=B(h)\) is fixed.

On a grid interval \([kB^{-n},(k+1)B^{-n}]\) in \([0,1]\), take the second difference at its midpoint with its two endpoints. The term \(j=n\) contributes \(-2B^{-nH}\). All terms \(j>n\) vanish at the three points since \(B\) is even. The total absolute contribution of \(j<n\) is at most
\[
 CB^{-2n}\sum_{j<n}B^{j(2-H)}
 \le \frac{C}{B^{2-H}-1}B^{-nH}.
\]
Choose \(B=B(h)\) so that \(C/(B^{1-h}-1)\le1\). The absolute second difference is then at least \(B^{-nH}\). Every interval of length \(s\le1\) contains a grid interval of length at least \(s/(2B)\), by taking the first mesh of size at most \(s/2\).

Set \(U=0\) on \(K_p\) and off \([0,1]\). On each complementary gap \(G=(b,b+\ell)\), put \(U(x)=\ell^H \Theta_H((x-b)/\ell)\). Then \(U^{-1}(0)\cap[0,1]=K_p\), and \(\|U\|_\infty\le C_h\). Also
\[
 |\Delta_t^2 U(x)|\le C_h |t|^H\qquad(x,t\in\mathbb R).
\]
The rescaled second-difference bound applies when all three sample points lie in one gap. Otherwise, each sample point with nonzero value lies within distance \(2|t|\) of an endpoint of its gap, so the endpoint bound controls all three values. In addition, for each subinterval of length \(s\) of the closure of one gap there are three equally spaced points in it at which the absolute second difference is at least \(c_h s^H\). This follows by rescaling the grid estimate, using \((2B)^{-H}\ge(2B)^{-(1+h)}\). The two endpoint bounds give \(U(x)\asymp_h\dist(x,K_p)^H\) on \([0,1]\).

\paragraph{Uniform control of the input.}
Write
\[
 D^\sigma V(x)=\gamma_\sigma\int_0^\infty
 \frac{V(x)-V(x-t)}{t^{1+\sigma}}\,dt,\qquad
 \gamma_\sigma=\frac{\sigma}{\Gamma(1-\sigma)}.
\]
We show that \(F=D^\sigma U\) has \([F]_{C^h(\mathbb R)}\le C_h\). On every interval of length \(2r\), \(U\) differs from the affine interpolant through its endpoint values by at most \(C_h r^H\). To see this, successively interpolate on dyadic subdivisions. Each step changes the interpolant by at most \(C_h(2^{-k}r)^H\) at generation \(k\), by the midpoint second-difference bound. The interpolants converge uniformly to \(U\) by continuity, and the sum is bounded since \(H\ge h\).

Choose a smooth even mollifier \(\varphi\) of integral one supported in \([-1,1]\), and let \(S_r U=\varphi_r*U\), with \(\varphi_r(x)=r^{-1}\varphi(x/r)\). Write \(v_j=S_{r/2}U-S_rU\), \(r=2^{-j}\), for \(j\ge0\). The difference of the convolution operators annihilates affine functions. At \(x\), subtract the affine interpolant on \([x-r,x+r]\) in both convolutions. Differentiating the kernels gives
\[
 \|v_j^{(k)}\|_\infty\le C_h r^{H-k},\qquad k=0,1,2 .
\]
For \(k=0,1\), use \(C_h r^{H-k}\min(1,t/r)\) in the numerator of the Marchaud integral for \(v_j^{(k)}\). This gives
\[
 \|(D^\sigma v_j)^{(k)}\|_\infty\le C_h r^{h-k},
 \qquad
 \gamma_\sigma\left(\frac1{1-\sigma}+\frac1{\sigma}\right)
 =\frac1{\Gamma(2-\sigma)}\le C .
\]
The same two bounds with \(r=1\) apply to \(D^\sigma S_1U\) by smoothness of the kernel and boundedness of \(U\). It follows that \(D^\sigma S_1U+\sum_{j\ge0}D^\sigma v_j\) converges uniformly. At two points a distance \(s\le1\) apart, summing \(C_h\min(r^h,s r^{h-1})\) over the dyadic \(r\)'s gives \(C_h s^h\). For \(s>1\), boundedness suffices.

To identify the sum with \(D^\sigma U\), fix \(\sigma<\alpha<\min(H,1)\). The estimates for \(v_j,v_j'\) imply convergence of \(S_1U+\sum_{j\ge0}v_j\) in \(C^\alpha\), since \([v_j]_{C^\alpha}\le C_h r^{H-\alpha}\). The sum equals \(U\) by telescoping and uniform approximation. The Marchaud integrals converge uniformly when the bounded inputs converge in \(C^\alpha\). Splitting at \(t=1\) gives the integrable bounds \(t^{\alpha-1-\sigma}\) near zero and \(t^{-1-\sigma}\) at infinity. This proves the asserted \(C^h\) estimate for \(F\).

Both \(U\) and \(F\) vanish on \((-\infty,0]\). For \(\lambda>0\), Fubini's theorem in the Laplace transform of \(D^\sigma U\) is justified by the same two bounds and the weight \(e^{-\lambda x}\) on \(x>0\). Integrating by parts gives
\[
 \gamma_\sigma\int_0^\infty(1-e^{-\lambda t})t^{-1-\sigma}\,dt
 =\lambda^\sigma .
\]
Thus \(\widehat F(\lambda)=\lambda^\sigma\widehat U(\lambda)\). Fractional integration has Laplace multiplier \(\lambda^{-\sigma}\) by direct integration of the kernel. Uniqueness of the Laplace transform and continuity now give \(I_{0+}^\sigma F=U\) on \([0,\infty)\).

\paragraph{A lower bound on each gap.}
Let \(J=[a,a+r]\) be contained in the closure of a gap. Splitting \(U=I_{0+}^{\sigma}F\) at \(a\) and subtracting \(F(a)\) gives, for \(x\in J\),
\begin{align*}
 U(x)&=\frac1{\Gamma(\sigma)}\int_a^x(x-t)^{\sigma-1}(F(t)-F(a))\,dt+P_a(x),\\
 P_a(x)&=\frac{F(a)x^\sigma}{\Gamma(1+\sigma)}
 +\frac1{\Gamma(\sigma)}\int_0^a (x-t)^{\sigma-1}(F(t)-F(a))\,dt .
\end{align*}
The local integral, including its prefactor, has absolute value at most \(C r^\sigma\osc_J F\) since \(1/\Gamma(1+\sigma)\) is bounded. On the right half of \(J\), differentiation twice under the integral for \(P_a\) gives
\[
 |P_a''(x)|\le C_h\left(a^h x^{\sigma-2}
 +\int_0^\infty(r/2+s)^{\sigma-3}s^h\,ds\right)
 \le C_h r^{H-2}.
\]
Indeed, \(F(0)=0\), \([F]_{C^h}\le C_h\), and \(a^h x^{\sigma-2}\le x^{H-2}\le(r/2)^{H-2}\).
The coefficients from differentiating the powers remain bounded for \(0<\sigma<1\). After scaling the integral, its tail is bounded by a constant times \(s^{h-2}\) for \(s\ge1\), which is integrable.

In a subinterval of that half of length \(\delta r\), \(0<\delta\le1/2\), take the three equally spaced points from the gap construction. The second difference of the local integral is at most \(4C r^\sigma\osc_J F\), and that of \(P_a\) is at most \(C_h\delta^2r^H\). Thus
\[
 c_h\delta^H r^H\le 4C r^\sigma\osc_J F+C_h\delta^2r^H .
\]
Fix \(\delta\) so small that \(C_h\delta^{1-h}\le c_h/2\). Since \(2-H\ge1-h\), the last term can be absorbed for every \(\sigma\), giving \(\osc_J F\ge a_h r^h\) with \(a_h=c_h\delta^{1+h}/(8C)>0\), uniformly in \(p,\sigma\).

\paragraph{Normalization and the Cantor dimension.}
Choose \(M_h\ge\max(1,a_h)\) larger than the uniform bound obtained above for \([F]_{C^h(\mathbb R)}\), and set \(f_p=F/M_h\) on \([0,1]\). For every interval \(I\), the coarse gap estimate in the proof of Theorem~\ref{th:direct} supplies a subinterval in a single closed gap of length at least \(p|I|/16\). Therefore
\[
 [f_p]_{C^h}\le1,\qquad
 \osc_I f_p\ge c_*p^h|I|^h,\qquad c_*=\frac{a_h}{16^h M_h}.
\]
The primitive is \(U/M_h\), so its zero set and \eqref{eq:rlmodeldistance} follow from the construction. The dimension formula for \(K_p\) was proved in Section~\ref{sec:direct}. The choice \(p=(\kappa/c_*)^{1/h}\) is admissible whenever \(0<\kappa\le 2^{-h}c_*\), with the same threshold for all \(0<\sigma<1\).

We also record the oscillation of the primitive when \(H<1\). For two points at distance \(s\le1\) in the unit profile, the sum of first differences is bounded by \(C\sum_j B^{-jH}\min(1,B^j s)\le C_{h,\sigma}s^H\). Rescaling proves the same bound within each gap. For points in different gaps, use \eqref{eq:rlmodeldistance} and an intervening point of \(K_p\). Conversely, the subinterval of length at least \(p|I|/16\) supplies a second difference of \(U\) of absolute value at least \(c_h(p|I|/16)^H\). Since a second difference is bounded by twice the oscillation, this proves
\begin{equation}\label{eq:rlmodeloscillation}
 c_{h,p}|I|^H\le \osc_I u_p\le C_{h,\sigma}|I|^H\qquad(H<1).
\end{equation}
\end{proof}

\begin{lemma}[Optimal gap fraction for the middle-$p$ Cantor set]\label{lem:gapfraction}
Let $K_p$ be the middle-$p$ Cantor set, $0<p<1$. For every nondegenerate closed interval $I\subset[0,1]$, set
$m_p(I)=\sup_G |I\cap G|$, where $G$ ranges over the open complementary
intervals of $K_p$ in $[0,1]$. Then
\[
 \inf_I \frac{m_p(I)}{|I|}=\frac{p}{1+2p}.
\]
\end{lemma}
\begin{proof}
Write $I=[a,b]$ and $m=m_p(I)$. If $I$ misses $K_p$, it lies in a single gap.
If it meets $K_p$ at just one point, one of the two portions on either
side of that point has length at least $|I|/2$ and lies in the closure
of a gap. In both cases $m\ge |I|/2\ge p|I|/(1+2p)$.

Otherwise let $x=\min(I\cap K_p)<y=\max(I\cap K_p)$. The nested basic
intervals containing $x$ and $y$ eventually separate, since their lengths
tend to zero. Let $Q$ be their last common basic interval. Its two children
contain $x$ and $y$ separately, so its central gap lies in $[x,y]$.
Consequently $m\ge p|Q|\ge p(y-x)$. Each of $[a,x)$ and $(y,b]$, if
nonempty, lies in a single gap and has length at most $m$. Thus
$|I|\le 2m+m/p$.

For equality, put $\rho=(1-p)/2$. The right child of the left first-generation
interval is $Q=[\rho-\rho^2,\rho]$, of length $L=\rho^2$. Its adjacent
gaps on the left and right have lengths $p\rho$ and $p$, respectively,
both greater than $pL$. Extend $Q$ by $pL$ at each end to form an interval
$I\subset[0,1]$. Each adjacent gap meets $I$ in length $pL$. Inside $Q$
the largest gap is its own central gap, also of length $pL$, since all
subsequent gaps are shorter. Hence $m_p(I)=pL$ and $|I|=(1+2p)L$.
\end{proof}

\begin{corollary}[Cantor deficits at a fixed oscillation ratio]\label{cor:rlcalibration}
Use the functions $f_p$ and the constant $c_*=a_h/(16^hM_h)$ from
Proposition~\ref{prop:rlmodel}. Fix $0<\kappa\le 2^{-h}c_*$ and set
\[
 p_0=(\kappa/c_*)^{1/h},\qquad p_1=\frac{p_0}{16-2p_0}.
\]
For $i=0,1$, $f_{p_i}\in\Fh$ and $Z_{\RL f_{p_i}}(0)=K_{p_i}$.
Writing $d(p)=\dH K_p=\dB K_p$, one has
\[
 \lim_{\kappa\downarrow0}
 \frac{1-d(p_1)}{1-d(p_0)}=\frac1{16}.
\]
\end{corollary}
\begin{proof}
Keep the same constants $a_h,M_h$ for both choices. On the closure of any
single gap the proof of Proposition~\ref{prop:rlmodel} gives
$\osc_J f_p\ge(a_h/M_h)|J|^h$ for every subinterval $J$. Applying this
bound to the closure of each nonempty $I\cap G$, taking the supremum over
$G$, and using Lemma~\ref{lem:gapfraction} gives
\[
 \osc_I f_p\ge\frac{a_h}{M_h}m_p(I)^h
 \ge\frac{a_h}{M_h}\left(\frac{p}{1+2p}\right)^h |I|^h .
\]
The choice $p_0$ uses the bound $m_p(I)\ge p|I|/16$ in
Proposition~\ref{prop:rlmodel}. For the refined bound, choose $p_1$ so
that $p_1/(1+2p_1)=p_0/16$. Solving gives the displayed value of $p_1$.
Since $0<p_1<p_0\le1/2$ and $(a_h/M_h)(p_0/16)^h=\kappa$, the same
normalized family supplies both admissible inputs. Their zero sets
follow from Proposition~\ref{prop:rlmodel}.

The exact Cantor dimension gives
\[
 1-d(p)=\frac{-\log(1-p)}{\log 2-\log(1-p)}
       =\frac{p}{\log 2}+O(p^2).
\]
As $p_1=p_0/16+O(p_0^2)$, the two deficits at fixed $h$, uniformly in $0<\sigma<1$, satisfy
\begin{align*}
 1-d(p_0)&=\frac{\kappa^{1/h}}{c_*^{1/h}\log 2}
                  +O_h(\kappa^{2/h}),\\
 1-d(p_1)&=\frac{\kappa^{1/h}}{16c_*^{1/h}\log 2}
                  +O_h(\kappa^{2/h}).
\end{align*}
Dividing proves the limit for both dimensions.
\end{proof}

\begin{proof}[Proof of Corollary~\ref{cor:jump}]
Fix the prescribed order \(\sigma_0\), and choose \(f=f_{p_1}\) from Corollary~\ref{cor:rlcalibration} at that order. Then \(u_0=I_{0+}^{\sigma_0}f\) is nonnegative, has zero set \(K_{p_1}\), and its zero set has Hausdorff and upper box dimension \(d(p_1)\ge 1-C_h\kappa^{1/h}\). For \(\sigma>\sigma_0\), the beta integral gives the semigroup identity
\[
 I_{0+}^{\sigma}f=I_{0+}^{\sigma-\sigma_0}u_0 .
\]
Indeed, the iterated left fractional integral is absolutely convergent by boundedness of \(f\) and integrability of each kernel. For every \(x>0\), \((0,x)\) contains an open subinterval of a complementary gap of \(K_{p_1}\). On it \(u_0\) and the kernel of \(I_{0+}^{\sigma-\sigma_0}\) are strictly positive. Thus this same input has \(I_{0+}^{\sigma}f(x)>0\) at every \(x>0\), while all its primitives vanish at zero.
\end{proof}

\section{A sharp upper bound for fractional primitives}\label{sec:rlupper}

For a compact nonempty $E\subset[0,1]$, $z\in E$, let
\[
 r_i=2^{-i},\qquad P_i(z)=r_i^{-1}\max_{|t-z|\le r_i}\dist(t,E),
 \qquad 0\le P_i(z)\le1 .
\]
The following finite-scale form is related to the mean-porosity
estimates of Koskela--Rohde and Beliaev--Smirnov \cite{KoskelaRohde,BeliaevSmirnov}.
\begin{lemma}[A finite-scale covering estimate]\label{lem:whitmean}
Let $0<h<1$, $0<b\le1$, and write $E_r=\{t\in\R:\dist(t,E)\le r\}$.
If $N\ge N_0(h,b)$ and
\[
 \inf_{z\in E}N^{-1}\sum_{i=0}^{N-1}P_i(z)^h\ge b ,
\]
then $|E_{2^{-N}}|\le C_{h,b}\exp(-c_h b^{1/h}N)$.
If the hypothesis holds for all sufficiently large $N$, then
$\dB E\le1-c_h' b^{1/h}$.
\end{lemma}
\begin{proof}
Fix such an $N$ and a point $z$. Let $F(t)=N^{-1}\#\{i<N:P_i(z)\ge t\}$
and $m=\sup_{0<t\le1}tF(t)$. Layer-cake integration gives
\[
 b\le\int_0^1h t^{h-1} F(t)\,dt
 \le\int_0^1h t^{h-1}\min(1,m/t)\,dt\le m^h/(1-h).
\]
There is consequently a dyadic $p\in[\lambda,1]$, with
$\lambda=((1-h)b)^{1/h}/4$, such that $pF(p)\ge\lambda$.
The choice of $p$ can depend on $z,N$. There are at most
$2+\log_2(1/\lambda)$ possible values.

Take the maximal half-open dyadic intervals $Q$ for which the concentric
closed triple misses $E$. The intervals are disjoint and cover $\R\setminus E$.
For $w\in Q$ the triple condition and its failure for the parent give
$|Q|\le\dist(w,E)\le4|Q|$. If $P_i(z)\ge p$, continuity along a segment
from $z$ gives $w$ with $|w-z|\le r_i$ and $\dist(w,E)=p r_i/2$.
The corresponding interval has $p r_i/8\le |Q|\le p r_i/2$ and lies in
$[-3,4]$. Each such $Q$ can account for at most four indices $i$ for a
fixed $p$. Its expansion by the factor $A=64/p$ contains the entire
interval $[z-2^{-N},z+2^{-N}]$.

Sum $S_A=\sum_{Q\subset[-3,4]}\mathbf1_{AQ}$ over this disjoint family.
For each integer $k\ge2$, duality and the uncentred Hardy--Littlewood
maximal operator $\mathcal M$ give $\|S_A\|_k\le C A k\,7^{1/k}$.
Indeed, for $\phi\ge0$,
$\sum_Q\int_{AQ}\phi\le A\int_{\cup Q}\mathcal M\phi$,
and $\|\mathcal M\|_{L^{k/(k-1)}\to L^{k/(k-1)}}\le Ck$ by its weak
$(1,1)$ inequality and the layer-cake formula. Chebyshev's inequality
with $k$ comparable to $t/(2CA)$ yields
$|\{S_A\ge t\}|\le C'\exp(-c't/A)$ for $t\ge4CA$.
For all points $z$ assigned this $p$, their $2^{-N}$-neighbourhood is
therefore contained in $\{S_A\ge N\lambda/(4p)\}$, of length at most
$C\exp(-cN\lambda)$ for sufficiently large $N$. Summing over the possible
$p$ gives the same exponential decay up to a prefactor depending on $b,h$.
The characterization of upper box dimension by lengths of neighbourhoods
proves the assertion.
\end{proof}

\begin{proof}[Proof of Theorem~\ref{th:rlmain}]
Fix $f\in\Fh$, write $Z=Z_{\RL f}(y)$, and assume $Z$ is nonempty.
Write $H=h+\sigma$, $g=f-f(0)$, and extend $g$ by zero on the left
and by $g(1)$ on the right. This preserves its $h$-H\"older bound.
Put $v=K_\sigma*g$ on $\R$, where
$K_\sigma(t)=\mathbf1_{\{t>0\}}t^{\sigma-1}/\Gamma(\sigma)$.
Throughout the proof $C_h$ is independent of $\sigma$, including at $H=1$.

\smallskip\noindent
\emph{Regularity and the level constraint.}
In this proof $\Delta_t v(x)=v(x+t)-v(x)$ and $\Delta_t^2=\Delta_t\Delta_t$ are forward differences. A centered second difference is obtained by translation. The uniform estimate available
on both sides of $H=1$ is
\begin{equation}\label{eq:uni-second}
 \|\Delta_t^2 v\|_\infty\le C_h t^H\qquad(t>0).
\end{equation}
Indeed $\int_\R\Delta_t^2K_\sigma(s)\,ds=0$, by integration on
expanding intervals and passage to the limit at infinity. Subtract
$g(x)$ in $\int \Delta_t^2 K_\sigma(s)g(x-s)\,ds$.
The part $-2t\le s\le 2t$ is at most $C t^H/\Gamma(1+\sigma)$.
On $s>2t$, Taylor's formula bounds the absolute kernel by
$C t^2s^{\sigma-3}/\Gamma(\sigma)$. The remaining integral is at most
$C t^H/((2-H)\Gamma(\sigma))$, and $2-H\ge 1-h$.
The same calculation with one difference, using $s^{\sigma-2}$
for the tail, gives
\begin{equation}\label{eq:uni-first}
 \|\Delta_t v\|_\infty\le C_h t^H
 \quad\text{if }0<\sigma\le (1-h)/2 ,
\end{equation}
because $1-H\ge (1-h)/2$ in this range.

The left Marchaud derivative is
\[
 D^\sigma w(x)=b_\sigma
       \int_0^\infty [w(x)-w(x-t)]\,\frac{dt}{t^{1+\sigma}},
 \qquad b_\sigma=\frac{\sigma}{\Gamma(1-\sigma)}.
\]
We use $D^\sigma v=g$. Here are details justifying the identity even
at $H=1$. Fix $\sigma<\alpha<\min(1,H)$.
On any compact interval, \eqref{eq:uni-second} and dyadic iteration of
$2\Delta_t v=\Delta_{2t}v-\Delta_t^2v$ up to scale one give
$|\Delta_t v|\le C t^\alpha$ for $0<t<1$: bound the iterated second
differences by $C(2^jt)^\alpha$ and sum
$\sum_{j\ge0}2^{-j(1-\alpha)}$.
Smooth $g$ by convolution with an approximate identity supported in
$[0,\varepsilon]$, obtaining a smooth causal $g_\varepsilon$.
Then $v_\varepsilon=K_\sigma*g_\varepsilon$ is the corresponding
mollification of $v$. Integration by parts in the Marchaud formula and the
beta-integral semigroup identity give
$D^\sigma v_\varepsilon
=I^{1-\sigma}_{0+}I^\sigma_{0+}g_\varepsilon'=g_\varepsilon$
on the half-line. The local $\alpha$-H\"older bound passes to the
mollifications with a uniform constant on each compact interval.
Dominated convergence at zero and causality in the distant past now
give the identity for $v$.

On $[0,1]$ the original primitive equals
$v+f(0)x^\sigma/\Gamma(1+\sigma)$, with $|v(x)|\le C x^H$ at zero.
If $f(0)\ne0$ and $y=0$, remove the isolated point $0$ from $Z$.
Write $E$ for the remaining compact set, and omit the empty case.
If $f(0)\ne0$, then $E$ is separated from zero, also when $y\ne0$.
Choose $\psi\in C_c^\infty((0,\infty))$ equal to
$f(0)x^\sigma/\Gamma(1+\sigma)$ on a neighbourhood of $E$ in
this case. Take $\psi=0$ when $f(0)=0$. Thus $W=v+\psi$ equals $y$ on
$E$, and $D^\sigma W=g+D^\sigma\psi$. The last summand is Lipschitz:
differentiate its Marchaud integral and use the bounded first and
second derivatives of $\psi$. On sufficiently short intervals,
\eqref{eq:uni-second} holds for $W$ with constant $C_h+1$, since
$\|\Delta_t^2\psi\|_\infty\le\|\psi''\|_\infty t^2$.
Likewise \eqref{eq:uni-first} holds locally uniformly for $W$ in
its stated range. Denote by $R_0\le1$ a positive upper scale for
these bounds. $R_0$ may depend on the input, level and orders.

\smallskip\noindent
\emph{Bounds on an interval near the level set.}
Fix $z\in E$ and put
\[
 P(R)=R^{-1}\max_{|t-z|\le R}\dist(t,E),\qquad
 B_R=[z-R,z+R].
\]
If $8R\le R_0$ and $P(8R)\le1/16$, then
\begin{equation}\label{eq:uni-holes}
 \sup_{B_{2R}} |W-y|\le C_h (R P(8R))^H.
\end{equation}
To see this, write $d=8R P(8R)$. For $t\in B_{2R}$, the points
$t-2d,t+2d$ lie in $B_{8R}$, so each is within $d$ of $E$.
This brackets $t$ between two points of $E$ at distance at most
$6d$ from each other. If $d=0$, the assertion is immediate.
On an interval of length $\ell\le R_0$, linear interpolation of $W$
between the endpoints has error at most $C_h\ell^H$. In fact
\eqref{eq:uni-second} bounds the error at each successive dyadic
midpoint relative to interpolation at the preceding generation by
$C_h(2^{-k}\ell)^H$, and the sum is bounded uniformly since $H\ge h$.
Both endpoint values on the bracketing interval are $y$.
This proves \eqref{eq:uni-holes}.

Let $r=2^{-i}/8$, with $i$ sufficiently large, and suppose
$P(8r)<1/16$. Let $w=W$ on $B_{2r}$, extended by the respective endpoint
values on the two complementary half-lines. Put $d=rP(8r)$ and
$S=\osc_{B_{2r}}W\le C_h d^H$. Then
\begin{equation}\label{eq:uni-local}
 \sup_{B_r}|D^\sigma w|\le C_h d^h .
\end{equation}
When $d=0$, $w$ is constant. Otherwise use $S$ to bound the integrand
difference for $t\ge d$. For $0<t<d$ and $x\in B_r$ choose $k$ with
$d/2<2^kt\le d$. Dyadic iteration towards the left stays in $B_{2r}$
and gives
\[
 |w(x)-w(x-t)|\le C(t/d)S+
 C_h\sum_{\substack{j\ge0\\2^jt\le d}}2^{-j}(2^jt)^H.
\]
After multiplying by $b_\sigma t^{-1-\sigma}$ and integrating,
the total is bounded by
\[
 C_h d^h b_\sigma\left(\frac1{\sigma}+\frac1{1-\sigma}
           +\frac1h\sum_{j\ge0}2^{-j(1-\sigma)}\right).
\]
Here the summation follows by integrating $t^{H-1-\sigma}$ up to
$2^{-j}d$. To see uniformity at both ends of the order interval, put $s=1-\sigma$.
Concavity gives $1-2^{-s}\ge s/2$ for $0<s<1$. Hence
\[
 b_\sigma\left(\frac1\sigma+\frac1{1-\sigma}\right)
  =\frac1{\Gamma(2-\sigma)},\qquad
 b_\sigma\sum_{j\ge0}2^{-j(1-\sigma)}
  =\frac{\sigma s}{\Gamma(2-\sigma)(1-2^{-s})}
  \le\frac{2}{\Gamma(2-\sigma)}.
\]
The reciprocal gamma function is bounded on $[1,2]$.
This proves \eqref{eq:uni-local}.

\smallskip\noindent
\emph{The contribution of the past.}
Put $a=z-2r$. On $B_r$ the remaining part of $D^\sigma W$ equals
\[
 D^\sigma(W-w)(x)=b_\sigma
       \int_{-\infty}^{a}\frac{W(a)-W(t)}{(x-t)^{1+\sigma}}\,dt .
\]
Split this integral into shells $R\le z-t\le2R$, $R=2^j r$, $j\ge1$.
A shell contributes at most $C b_\sigma r R^{-1-\sigma}
\osc_{B_{2R}}W$ to the oscillation on $B_r$, by differentiating
the kernel. Shells with $8R>R_0$ contribute $O_{f,y,h,\sigma}(r)$
in total, uniformly in $z$, since $W$ is bounded on $(-\infty,2]$
and the kernel is separated from its singularity.
On the other shells, if $P(8R)\le 1/16$, \eqref{eq:uni-holes} gives
a contribution at most $C_h r^h 2^{-j(1-h)}P(8R)^h$,
using $P(8R)^H\le P(8R)^h$.

Suppose next that $P(8R)>1/16$. When $\sigma\le(1-h)/2$,
\eqref{eq:uni-first} gives $\osc_{B_{2R}}W\le C_h R^H$ and hence
the same bound after changing $C_h$. For $\sigma>(1-h)/2$, define
$L_R$ to be the slope of the line interpolating $W$ on $B_{2R}$.
The interpolation error estimate above yields
$|L_{2R}-L_R|\le C_h R^{H-1}$ whenever $8R\le R_0$: evaluate
the larger interpolant at the two endpoints of the smaller interval.
Since $P(8r)<1/16$, \eqref{eq:uni-holes} gives $|L_r|\le C_h r^{H-1}$.
Telescoping the slopes and using the interpolation error once more gives
\[
 \osc_{B_{2R}} W
 \le C_h(j+1)(R^H+R r^{H-1}).
\]
In particular, at $H=1$ each slope increment is $O_h(1)$ and the
accumulated factor is $j+1$. No bound on a first derivative at the critical
order is needed. The corresponding shell bound is at most
$C_h r^h(j+1)(2^{-j(1-h)}+2^{-j\sigma})P(8R)^h$,
where $P(8R)>1/16$ was used to insert its $h$-th power.
Thus in all cases we can use the summable weights
$A_j=(1+j)2^{-j(1-h)/2}$, with
$\sum_{j\ge0}A_j=(1-2^{-(1-h)/2})^{-2}$.

Finally $B_r\cap[0,1]$ has length at least $r$. The lower oscillation
bound for $g$, the Lipschitz correction $D^\sigma\psi$, the shell estimates
and \eqref{eq:uni-local} give, with $P_k(z)=P(2^{-k})$,
\begin{equation}\label{eq:rlshell}
 \kappa \le C_h\sum_{j=0}^{i} A_j P_{i-j}(z)^h + e_i(z) ,
 \qquad \sup_{z\in E}|e_i(z)|\longrightarrow0 .
\end{equation}
If $P_i(z)\ge1/16$ the inequality holds immediately by $\kappa\le1$,
so this case imposes no additional restriction. Summing over
$i_0\le i<N$, where $\sup_{z\in E}|e_i(z)|\le\kappa/2$ for $i\ge i_0$, yields
\[
 \frac{\kappa}{2}(N-i_0)
 \le C_h\left(\sum_{j\ge0}A_j\right)\sum_{k=0}^{N-1}P_k(z)^h .
\]
For $N\ge 2i_0$, division by $N$ gives the hypothesis of
Lemma~\ref{lem:whitmean} with $b=c_h\kappa$. Dependence of $i_0$ on the
input, height and order affects only the starting scale. Thus
$\dB E\le1-c_h\kappa^{1/h}$. Adjoining an isolated point preserves
this upper bound, with $c_h$ decreased if necessary. Since $\dH Z\le\dB Z$,
the Hausdorff bound follows. For the reverse extremal inequality, take
$p_1$ from Corollary~\ref{cor:rlcalibration}. For every
$0<\kappa\le 2^{-h}c_*$ its normalized input belongs to $\Fh$ and
has zero set $K_{p_1}$ after integration. Both dimensions are $d(p_1)$.
Here $p_1\le C_h\kappa^{1/h}$ and $1-d(p_1)\le C p_1$.
The same $c_*=c_*(h)$ works at every $0<\sigma<1$, so the constant
in this inequality and its admissible range of $\kappa$ depend only on $h$.
\end{proof}

\begin{corollary}\label{cor:rlband}
Let $0<h<1$, $0<\sigma<1-h$, $H=h+\sigma$, $0<\kappa\le1$, $f\in\Fh$ and $u=\RL f$.
There is a constant $c_{h,\sigma}>0$ such that
\[
 \sup_{y\in\R}|B_u(y,\epsilon)|
 \le C_{h,\sigma,\kappa}\,
        \epsilon^{\,c_{h,\sigma}\kappa^{1/h}/H},
 \qquad 0<\epsilon<\epsilon_0(h,\sigma,\kappa,|f(0)|).
\]
At fixed $h,\sigma$, the order $\kappa^{1/h}$ of the exponent is optimal even at height zero.
\end{corollary}
\begin{proof}
All implicit constants in this proof may depend on $h,\sigma$.
Let $g=f-f(0)$ and extend $v=\RL g$ from $[0,1]$ by zero to
the left and by its value at $1$ to the right. Lemma~\ref{lem:frac}
gives $[v]_{C^H(\R)}\le C$ and $D^\sigma v=g$ on $[0,1]$.
For $0<\epsilon<1$, put
\[
 \theta=\min\{1,(1-H)/(8H(1-\sigma))\},\qquad
 a_\epsilon=\epsilon^\theta,\qquad J=[a_\epsilon,1].
\]
The interval $[0,a_\epsilon]$ has length $\epsilon^\theta$.
The correction $u-v=f(0)x^\sigma/\Gamma(1+\sigma)$ has Lipschitz
constant $L\le C_\sigma |f(0)|\epsilon^{-\theta(1-\sigma)}$ on $J$.

Fix $y\in\R$ and let $E=J\cap B_u(y,\epsilon)$, omitting the empty case.
Compute $P_i$ relative to this compact set. If $z,e\in E$, then
$|v(e)-v(z)|\le2\epsilon+L|e-z|$. Comparison with a nearest point $e$ to
$t\in[z-r_i,z+r_i]$ gives
\begin{equation}\label{eq:rlnearE}
 |v(t)-v(z)|\le C(r_iP_i(z))^H+2Lr_i+2\epsilon .
\end{equation}
For $r=2^{-n}$ with $n\ge2$, clamp $v$ to its endpoint values outside
$[z-2r,z+2r]$, calling the result $w$. With $S=\osc_{[z-2r,z+2r]}v$,
the Marchaud integrand difference of $w$ is at most $\min(Ct^H,S)$.
Splitting its integral where the two bounds agree yields
$\|D^\sigma w\|_\infty\le CS^{h/H}$. By \eqref{eq:rlnearE} at $i=n-1$,
this is at most
\[
 C r^h\left(P_{n-1}^h+(Lr^{1-H})^{h/H}
                  +(\epsilon/r^H)^{h/H}\right).
\]
Here and below $P_i=P_i(z)$.

On $[z-r,z+r]$ the oscillation contributed by a shell of
$D^\sigma(v-w)$, at $R\le z-t\le2R$ with $R=2^jr$, $j\ge1$,
is at most $CrR^{-1-\sigma}\sup_t|v(z-2r)-v(t)|$.
This follows by differentiating the same tail kernel used above.
For $1\le j\le n-1$, \eqref{eq:rlnearE} at radius $2R$ bounds the
numerator by $C(R^HP_{n-1-j}^H+LR+\epsilon)$. After division by $r^h$,
the shell therefore contributes at most
\[
 C\left(2^{-j(1-h)}P_{n-1-j}^h
     +2^{-j\sigma} Lr^{1-H}
     +2^{-j(1+\sigma)}\epsilon/r^H\right).
\]
For $j\ge n$ use the global $C^H$ bound on $v$ and sum
$C\sum_{j\ge n}2^{-j(1-h)}\le C r^{1-h}$.
The lower bound on $\osc g$ on $[z-r,z+r]\cap[0,1]$ now gives
\begin{align*}
 \kappa&\le C\sum_{j=0}^{n-1}2^{-j(1-h)}P_{n-1-j}^h+e_n,\\
 0\le e_n&\le C\left[(Lr^{1-H})^{h/H}+Lr^{1-H}
         +(\epsilon/r^H)^{h/H}+\epsilon/r^H+r^{1-h}\right].
\end{align*}
Choose
\[
 N=\left\lfloor H^{-1}\log_2
       \bigl(\kappa^{H/h}/(B\epsilon)\bigr)\right\rfloor
\]
with $B=B_{h,\sigma}$ sufficiently large. For $n\le N$,
$\epsilon/r^H\le\kappa^{H/h}/B$, so the terms involving this quotient
sum to at most $\kappa/4$, including their prefactor. For $N/2\le n\le N$,
\[
 Lr^{1-H}\le C_{h,\sigma,\kappa}|f(0)|
      \epsilon^{(1-H)/(2H)-\theta(1-\sigma)}\longrightarrow0 .
\]
Thus $e_n\le\kappa/2$ on this range for all sufficiently small
$\epsilon$, uniformly in $y,z$. Summing over the latter half of the
indices and using the geometric series gives
$\sum_{i=0}^{N-1}P_i(z)^h\ge c_{h,\sigma}\kappa N$.
The finite-scale statement of Lemma~\ref{lem:whitmean} now bounds
$|E|\le C_{h,\sigma,\kappa}\exp(-c_{h,\sigma}\kappa^{1/h}N)$.
Adding $\epsilon^\theta$ and decreasing $c_{h,\sigma}$ so that
$c_{h,\sigma}/H\le\theta$ proves the estimate.

For sufficiently small $\kappa$ the example of
Proposition~\ref{prop:rlmodel} with $p=(\kappa/c_*)^{1/h}$ satisfies
$|u(x)|\asymp_{h,\sigma}\dist(x,K_p)^H$.
The Cantor neighbourhood estimate in the proof of
Corollary~\ref{cor:directband} therefore gives
$|B_u(0,\epsilon)|\asymp_{p,h,\sigma}\epsilon^{(1-d(p))/H}$.
Since $1-d(p)\asymp p$, this proves the sharp order of the exponent.
\end{proof}

\section{Logarithmic losses and occupation near a level}\label{sec:log}

\begin{proof}[Proof of Theorem~\ref{th:log}]
First suppose $0<a\le1$ and fix $y\in\R$. In the middle half of an
interval $I$ of length $r$, some point $z$ satisfies
\[
 |f(z)-y|\ge A\kappa r^h L(r)^{-\beta},
 \qquad A=2^{-1-h}(1+\log 2)^{-\beta}.
\]
Indeed, at least one of the extreme values differs from $y$ by half
the oscillation. From $z$ one can move in one direction inside that half
by at least $r/4$. Choose $b=\min\{1/8,(A/4)^{1/h}\}$. The upper bound
in \eqref{eq:logclass} shows that a segment of length
$b\kappa^{1/h}rL(r)^{-a}$ inside that half misses $B_f(y,\epsilon)$
whenever $\epsilon\le (A/2)\kappa r^h L(r)^{-\beta}$.
Deleting its interior leaves two intervals of lengths between $r/4$ and
$3r/4$.

Start with $[0,1]$ and repeat. Generation $j$ has lengths at least
$4^{-j}$. Write $v=\log(1/\epsilon)$ and
$N=\lfloor v/(2h\log4)\rfloor$. The deletion condition holds throughout
the first $N$ generations for large $v$ depending only on $h,\beta,\kappa$,
since $(A/2)\kappa e^{-v/2}(1+N\log4)^{-\beta}\ge e^{-v}$.
Every generation-$j$ parent, $j<N$, loses at least the fraction
$b\kappa^{1/h}(1+j\log4)^{-a}$. The total surviving length is bounded by
\[
 \exp\!\left(-b\kappa^{1/h}\sum_{j=0}^{N-1}(1+j\log4)^{-a}\right).
\]
An integral comparison bounds the sum from below by $c_{a,h} G_a(v)$
for all large $v$. This proves \eqref{eq:lograte} for all heights and
the lower bound in \eqref{eq:log_opt}.

For the examples fix $0<t\le1/4$ and, starting with $[0,1]$, remove a
central open interval of relative length $p_n=t n^{-a}$ from every
surviving interval at stage $n\ge1$. Denote the limiting compact set by
$K$. Put
\[
 D_0=1,\qquad D_n=\prod_{j=1}^n(1-p_j),\qquad
 \ell_n=2^{-n}D_n,\qquad g_n=p_n\ell_{n-1}.
\]
These are the remaining length, the length of a generation-$n$ interval,
and the length of a gap opened at generation $n$, respectively.
The ratio $\ell_n/\ell_{n-1}$ lies in $[3/8,1/2]$.
Use the gap function $U_{K,h}$ in \eqref{eq:glue}, taking all signs
positive. Its $h$-H\"older seminorm is bounded independently of $t$.
If the middle half of $I$, $|I|=r$, misses $K$, it lies in one gap and
Lemma~\ref{lem:tent} gives oscillation at least $c_h r^h$. Otherwise choose
a point of $K$ in that half and follow its nested intervals until
$\ell_n\le r/4$ for the first time. Then $\ell_n>3r/32$ and the basic
interval is contained in $I$. Since $\ell_n\le 2^{-n}$, we have
$n+1\le C L(r)$. The next gap thus has length at least
$c_a t r L(r)^{-a}$. Oscillation on that gap gives the lower estimate in
\eqref{eq:logclass} with constant $c_{h,a}t^h$. After multiplying by a
fixed positive constant depending only on $h$, obtain $f_t$ with upper
constant one and lower constant at least $c_0t^h$, $c_0=c_0(h,a)>0$.
Taking $t=(\kappa/c_0)^{1/h}$ gives the desired class for small $\kappa$.

The functions satisfy
\begin{equation}\label{eq:logdist}
 |f_t(x)|\asymp_h \dist(x,K)^h .
\end{equation}
This follows by rescaling \eqref{eq:tentdistance} on each gap.

For $K_\delta=\{x\in[0,1]:\dist(x,K)\le\delta\}$ choose $n$ with
$g_{n+1}\le2\delta<g_n$, possible for small $\delta$ since $g_n$
strictly decreases to zero. The surviving generation-$n$ intervals,
of total length $D_n$, lie in $K_\delta$ since all subsequent gaps have
length at most $2\delta$. Each earlier gap contributes $2\delta$, so
\begin{equation}\label{eq:logtube}
 |K_\delta|=D_n+2\delta(2^n-1)=(1+O(p_n))D_n.
\end{equation}
In the second step use $2^n g_n/D_n=2p_n/(1-p_n)$.
Since $p_n\to0$, we have $\log D_n=o(n)$, whence
$n\sim\log(1/\delta)/\log2$ for fixed $t,a>0$.

If $0<a<1$, expansion of $\log(1-p_j)$ gives
$-\log D_n\sim t n^{1-a}/(1-a)$ because the sum of the quadratic remainders
is $o(n^{1-a})$. Combining \eqref{eq:logdist} and \eqref{eq:logtube}
yields the fixed-height limit
\begin{equation}\label{eq:logmodel_subcritical}
 \lim_{\epsilon\downarrow0}
 \frac{-\log |B_{f_t}(0,\epsilon)|}
      {(\log(1/\epsilon))^{1-a}}
 =\frac{t}{(1-a)(h\log2)^{1-a}}.
\end{equation}
If $a=1$, the product is
$D_n=\Gamma(n+1-t)/(\Gamma(1-t)\Gamma(n+1))\sim
 n^{-t}/\Gamma(1-t)$. In this case the band has a first-order asymptotic,
\begin{equation}\label{eq:logmodel_critical}
 |B_{f_t}(0,\epsilon)|
 \sim\frac{(h\log2)^t}{\Gamma(1-t)}(\log(1/\epsilon))^{-t}.
\end{equation}
The two comparison radii for $\delta$ in \eqref{eq:logdist} are fixed
multiples of $\epsilon^{1/h}$, so both give the same asymptotic in
\eqref{eq:logmodel_critical} and the same limit in
\eqref{eq:logmodel_subcritical}. Since $Q_{f_t}$ dominates the band
length at height zero, this proves the upper bound in \eqref{eq:log_opt}.

Finally, $\log D_n=o(n)$ gives $2^{-n}\le C_s\ell_n^s$ for each
$0<s<1$. The probability measure on $K$ assigning mass $2^{-n}$
to each generation-$n$ interval satisfies $\mu(I)\le C_s' |I|^s$.
In fact, when $\ell_n\le |I|<\ell_{n-1}$, the interval meets at most
$2+|I|/\ell_n\le 5$ such intervals, by disjointness of their interiors.
The mass distribution principle gives $\dH K=1$. For $a>1$,
the convergence of $\sum p_n$ gives $|K|=\prod_{n\ge1}(1-p_n)>0$.
\end{proof}

\begin{corollary}\label{cor:loweronly}
Given $0<h<1$ and $0<b<h$, there exists a $b$-H\"older continuous function $w$ with $\osc_I w\ge c |I|^h$ on every interval and with a zero set of positive measure.
\end{corollary}
\begin{proof}
Use Theorem~\ref{th:log} with upper exponent $b$ and any $\beta>b$. Its positive-measure example has $\osc_I w\ge c_0 r^b L(r)^{-\beta}$. The quotient $r^{b-h}L(r)^{-\beta}$ is positive on $(0,1]$ and tends to infinity at zero, so it has positive infimum.
\end{proof}

\section{Exceptional heights and simultaneous large fibers}\label{sec:levels}

Esser and Seuret establish the unrestricted H\"older-class upper
bound and its optimality in \cite[Theorems 1.4 and 1.5]{Esser}.
We give a restricted-domain version of the counting bound and then
construct functions subject to a specified lower oscillation.

\begin{lemma}\label{lem:fibercount}
Let \(f\) be \(h\)-H\"older on \([0,1]\), let \(Y\subset\R\) be
compact, and let \(P=f^{-1}(Y)\ne\varnothing\) have upper box
dimension \(d_P\). If \(0<s\le d_P\), then
\[
 \dH(E_s(f)\cap Y)\le \min\{1,(d_P-s)/h\}.
\]
For \(s>d_P\) the intersection is empty.
\end{lemma}
\begin{proof}
Every fiber over \(Y\) is contained in \(P\), which gives the last
assertion. Fix \(0<\epsilon<s\). At scale \(r=2^{-n}\), mark the
closed mesh intervals in the domain that meet \(P\). There are at
most \(C_\epsilon r^{-d_P-\epsilon}\) such intervals. Each image
meets at most \(2+\lceil[f]_{C^h}\rceil\) closed height bins of
length \(r^h\). Call a height bin heavy when it meets the images of
at least \(r^{-s+\epsilon}\) marked intervals. Counting incidences
shows that at most \(C'_\epsilon r^{-d_P+s-2\epsilon}\) bins are
heavy. For \(y\in E_s(f)\cap Y\) the lower box dimension of its
compact fiber is at least \(s\). Thus for all sufficiently large
\(n\), at least \(r^{-s+\epsilon}\) marked intervals meet that
fiber, and the bin containing \(y\) is heavy. For
\(ht>d_P-s+2\epsilon\), the sum of the \(t\)-powers of the
diameters of all heavy bins over all \(n\ge n_0\) tends to zero as
\(n_0\to\infty\). Letting \(\epsilon\downarrow0\) proves the bound.
\end{proof}

\begin{proof}[Proof of Theorem~\ref{th:spectrum}]
Apply Lemma~\ref{lem:fibercount} with \(Y=f([0,1])\) for the upper
bound. For the construction let \(0<p\le1/2\), put
\(\rho=(1-p)/2\), and form the middle-\(p\) Cantor set \(K_p\).
Its basic intervals of generation \(n\) have length \(\rho^n\).
It has dimension \(D=\log2/\log(1/\rho)\). We take \(p\) small
enough that \(D>s\).

Write the unique binary address of \(x\in K_p\) as
\((e_1,e_2,\ldots)\). Take
\[
 \theta=1-s/D,\qquad q=\rho^{h/\theta}=2^{-h/(D-s)}<1/2.
\]
Designate the positions \(n_j\) at which
\(\lfloor\theta n\rfloor\) increases. On \(K_p\), prescribe
\[
 F(x)=(1-q)\sum_{j\ge1}q^{j-1}e_{n_j}.
\]
The image is the two-branch Cantor set of contraction ratio \(q\).
If two addresses first differ at position \(n\), their points
are at least \(p\rho^{n-1}\) apart and their images differ by at
most \(q^{\lfloor\theta(n-1)\rfloor}\le q^{-1}\rho^{h(n-1)}\).
Multiplication of \(F\) by a positive constant therefore yields
a function \(G\) on \(K_p\) with \(h\)-H\"older seminorm at most
one. The image \(Y=G(K_p)\) has dimension
\[
 \dH Y=\frac{\log2}{\log(1/q)}=\frac{D-s}{h}.
\]
Each \(y\in Y\) fixes the digits at the designated positions and
leaves all other digits free. The subset of its fiber in \(K_p\)
has dimension \(s\). Indeed its generation-\(n\) intervals number
\(2^{n-\lfloor\theta n\rfloor}\), giving the upper bound.
Assigning equal independent weights to the free digits gives each
such interval mass \(2^{-(n-\lfloor\theta n\rfloor)}
\le \rho^{ns}\). An interval of length between \(\rho^{n+1}\)
and \(\rho^n\) meets at most three generation-\(n\) intervals, since
they have disjoint interiors and equal length. This bounds its mass
by \(3\rho^{-s}\) times its length to the power \(s\), which proves
the lower bound.

On each complementary interval \((a,a+\ell)\) of \(K_p\), extend
\(G\) by the affine interpolant of its endpoint values plus
\(\ell^h T_h((x-a)/\ell)\), with \(T_h\) from Lemma~\ref{lem:tent}.
The interpolant has \(h\)-H\"older seminorm at most one on the
gap. Thus the extension has seminorm bounded solely in terms of
\(h\). For points in different gaps, split their interval at the
two intervening gap endpoints and use concavity of \(r^h\) on the
resulting at most three segments. On every subinterval \(J\) of a
single gap, the oscillation is at least \(c_h|J|^h\) because the affine
interpolant vanishes in the midpoint second difference used in
Lemma~\ref{lem:tent}.

Every interval \(I\subset[0,1]\) contains a subinterval of length
at least \(p|I|/16\) in one gap. If the middle half of \(I\)
misses \(K_p\), use that half. Otherwise choose a point of \(K_p\)
in it and take the first basic interval on its branch whose length
is at most \(|I|/4\). This interval lies in \(I\) and has length
greater than \(\rho|I|/4\ge |I|/16\). Its middle gap has the
claimed length. After a further positive rescaling, the extension
thus belongs to \(\mathcal F_h(c_h p^h)\), with \(c_h>0\) independent of
\(p,s\). Rescaling also rescales \(Y\) and preserves its dimension
and all fiber dimensions. Taking \(p=(\kappa/c_h)^{1/h}\) and
using \(1-D\le C p\) for \(p\le1/2\) proves
\eqref{eq:spectrumerror}.
\end{proof}

There is a quantitative improvement at fixed \(\kappa\) when a
porosity condition is imposed on the heights. Say that a compact
\(Y\subset\R\) has interval porosity \(\eta>0\) if every sufficiently
short interval \(J\subset\R\) contains an open interval of length
at least \(\eta |J|\) disjoint from \(Y\).

\begin{proposition}\label{prop:porousheights}
If \(f\in\Fh\) and \(Y\) has interval porosity \(\eta\),
then \(P=f^{-1}(Y)\), when nonempty, satisfies
\[
 \dB P\le 1-c_h(\kappa\eta)^{1/h}.
\]
Consequently \(E_s(f)\cap Y\) is empty for
\(s>1-c_h(\kappa\eta)^{1/h}\), and otherwise, for \(s>0\),
\[
 \dH(E_s(f)\cap Y)
 \le \min\{1,(1-s-c_h(\kappa\eta)^{1/h})/h\}.
\]
\end{proposition}
\begin{proof}
Let \(I\) be a sufficiently short interval of length \(r\).
Its image is an interval of length between \(\kappa r^h\)
and \(r^h\). Choose a missing height interval in it of length
\(\ell\ge\eta\kappa r^h\) and take \(x\in I\) mapping to its
midpoint. The part of \(I\) within distance \((\ell/4)^{1/h}\)
of \(x\) avoids \(P\) and has length at least \((\ell/4)^{1/h}\).
Apply this construction inside the middle half of each parent
interval and use Lemma~\ref{lem:delete}. This proves the first
assertion. Lemma~\ref{lem:fibercount} proves the others.
\end{proof}

For fixed \(h,s\) in Theorem~\ref{th:spectrum}, the constructed
sets of heights have interval porosity bounded below by
\(\eta_{h,s}>0\) independently of small \(\kappa\).
Indeed \(D-s\in[(1-s)/2,1-s]\) for all sufficiently small \(p\),
so \(q\) stays in a compact subinterval of \((0,1/2)\). The
middle-gap argument in the proof, applied to the height Cantor set,
gives the claimed uniform porosity, including intervals meeting the
endpoints by using the same basic-interval argument. Dilation of
the heights affects only the starting scale. It follows that for
each fixed \(0<\eta\le\eta_{h,s}\), the supremum of
\(\dH(E_s(f)\cap Y)\) over \(f\in\Fh\) and compact
\(\eta\)-porous height sets \(Y\) differs from \((1-s)/h\) by
a quantity comparable to \(\kappa^{1/h}\), with constants allowed
to depend on \(h,s,\eta\).

\section{Graph dimensions and the scope of the estimates}\label{sec:scope}

\begin{corollary}\label{cor:graph}
For each $0<h<1$ there is an $f$ satisfying \eqref{eq:class} for some $\kappa>0$ with
\[
 \dH Z_f(0)>\dB\operatorname{graph}f-1.
\]
For every $0<\sigma<1$ there also exists such an input for which
$u=\RL f$ satisfies $\dH Z_u(0)>\dB\operatorname{graph}u-1$.
In both assertions the same inequality holds with Hausdorff dimension on the right.
\end{corollary}
\begin{proof}
If $w$ is $b$-H\"older on $[0,1]$, $0<b<1$, its graph above a mesh
interval of length $r$ can be covered by at most $2+[w]_{C^b}r^{b-1}$
squares of side $r$, up to rounding. Hence $\dB\operatorname{graph} w\le2-b$.
For the direct example take the normalized $U_{K_p,h}$ of
Section~\ref{sec:direct} with $d(p)>1-h$. For the fractional example
take the primitive in Proposition~\ref{prop:rlmodel}. If $H=h+\sigma<1$,
it is $H$-H\"older by \eqref{eq:rlmodeloscillation}, so it suffices to choose $p$ with $d(p)>1-H$.
If $H\ge1$, its second differences on the line are bounded by $C_h |t|^H$.
On bounded intervals the dyadic identity
$2\Delta_t u=\Delta_{2t}u-\Delta_t^2u$ for forward differences gives
a $C^\alpha$ bound for every $0<\alpha<1$ by iteration up to scale one
and summation of $\sum_{j\ge0}2^{-j(1-\alpha)}$.
Here we use the bounded extension of the gap profile by zero.
Letting $\alpha\uparrow1$ bounds the upper box dimension of the graph
by one, whereas $d(p)>0$. Finally $\dH\operatorname{graph} w\le\dB\operatorname{graph}w$.
\end{proof}

The fixed-level estimate of Theorem~\ref{th:rlmain} applies throughout
$0<h,\sigma<1$. The band estimate of Corollary~\ref{cor:rlband} uses
the subcritical first-difference bound and is stated for $h+\sigma<1$.
The best leading coefficient in \eqref{eq:extremal} and the precise spectrum
of exceptional heights at a prescribed $\kappa>0$ in
Theorem~\ref{th:spectrum} are open questions within these estimates.

\section{Lower oscillation alone and higher integration orders}\label{sec:extensions}
\subsection{A lower oscillation bound alone}
Corollary~\ref{cor:loweronly} concerns the input itself. The following
construction produces positive-measure zero sets after fractional integration.
\begin{proposition}[A positive-measure zero set after fractional integration]\label{prop:sigma-lower-only}
For every $0<h<1$, $0<\sigma<1$ and $m>0$, there is a continuous
$f$ on $[0,1]$ with $\osc_I f\ge m|I|^h$ on every nondegenerate interval
such that $\{I_{0+}^{\sigma}f=0\}$ has positive Lebesgue measure.
In particular the largest possible Hausdorff dimension and upper box
dimension are both $1$, for every such $\sigma$.
\end{proposition}
\begin{proof}
Choose $0<b<h$ and put $H=b+\sigma$. Starting from
$[0,1]$, delete from the middle of each surviving interval at step $n\ge1$
the open fraction $p_n=1/(4n^2)$. The limiting set $K$ has length
$\prod_{n\ge1}(1-p_n)>0$. Write $\ell_n$ for the common length at step
$n$, so that $\ell_0=1$ and $3/8\le\ell_n/\ell_{n-1}<1/2$.

Apply the profile construction in Proposition~\ref{prop:rlmodel} with
$b$ in place of $h$. On each gap $(a,a+\ell)$ of $K$ put
$U(x)=\ell^H \Theta_H((x-a)/\ell)$, and put $U=0$ on $K$ and off $[0,1]$.
The proof through the single-gap estimate uses only the disjointness
of the gaps, their zero endpoint values and the rescaled profile.
It therefore gives $I_{0+}^{\sigma}F=U$ for $F=D^\sigma U$,
$[F]_{C^b}\le C_b$ and $\osc_J F\ge c_b|J|^b$ on every subinterval
of a single closed gap. The positive profile gives $Z_U(0)=K$.

Let $I$ have length $r$. If its middle half misses $K$, that half lies in
one gap. Otherwise choose $z\in K$ in the middle half and follow its
basic intervals until $\ell_n\le r/4$ for the first time. This interval
lies in $I$ and $\ell_n>3r/32$. Since $\ell_{n-1}>r/4$ and
$\ell_{n-1}\le 2^{-(n-1)}$, we have $n+1\le C\log(e/r)$.
Its middle gap at the next step has length $p_{n+1}\ell_n$.
In both cases $I$ contains a single-gap segment of length at least
$c r(\log(e/r))^{-2}$. Consequently
\[
 \osc_I F\ge c_{b,\sigma} r^b(\log(e/r))^{-2b}\ge c_{h,b,\sigma}r^h .
\]
The last inequality follows because $r^{b-h}(\log(e/r))^{-2b}$ is
positive on $(0,1]$ and tends to infinity at zero. Taking $f$ to be a positive multiple of $F$ gives the prescribed $m$ and preserves the zero set.
\end{proof}

\subsection{Orders greater than or equal to one}
The power of $\kappa$ also applies to any fixed higher order. Here a
uniform comparison is available on each bounded range of positive orders.

\begin{corollary}[Sharp order on bounded ranges of integration orders]\label{cor:higher}
For every $0<h<1$ and finite $S>0$ there are $c_h,C_{h,S},\kappa_{h,S}>0$
such that for either $\dim_*=\dH$ or $\dim_*=\dB$,
\[
 c_h\kappa^{1/h}\le 1-D_*(h,\sigma,\kappa)
 \le C_{h,S}\kappa^{1/h}
 \qquad(0<\sigma\le S,\ 0<\kappa\le\kappa_{h,S}).
\]
The universal upper dimension bound $1-c_h\kappa^{1/h}$ holds for
every nonempty level and all $\sigma>0$. Under the lower oscillation
bound alone, positive-measure zero sets are possible at every such order.
\end{corollary}
\begin{proof}
Write $\sigma=n+\tau$, $n$ a nonnegative integer and $0\le\tau<1$,
using $I_{0+}^0 f=f$. The case $n=0$ is Theorem~\ref{th:rlmain}
and Proposition~\ref{prop:sigma-lower-only}. Suppose $n\ge1$.
The semigroup identity and the fundamental theorem of calculus give
$(I_{0+}^{\sigma}f)^{(n)}=I_{0+}^{\tau}f$ on $[0,1]$. If a continuously
differentiable function has $m$ ordered points of the same height at
mutual distances greater than $r$, Rolle's theorem applied to the
first and second, third and fourth, and subsequent pairs yields
$\lfloor m/2\rfloor$ zeros of its derivative at mutual distances greater
than $r$. Iteration shows that the upper box dimension of any nonempty
level set of $I_{0+}^n(I_{0+}^\tau f)$ is bounded by that of the zero set
of $I_{0+}^\tau f$, with bound zero if one of the derivative zero sets is
empty. Indeed the factor $2^n$ and the additive error $2^n-1$ in packing
numbers disappear in the dimension. For $0<\tau<1$ the bound on the derivative zero set follows from
Theorem~\ref{th:rlmain}. When $\tau=0$, Theorem~\ref{th:direct} applies to
$f$ itself. Taking the smaller of the two constants yields one $c_h>0$
for every $\sigma>0$ and $0<\kappa\le1$.

For the lower example, make the following change to the gap profile of
Proposition~\ref{prop:rlmodel} with $H=h+\tau$. Fix a nonnegative
$\chi\in C^\infty_c((0,1))$ positive on an interval. Choose
a polynomial $P$ of degree at most $n-1$ so that
\[
 V_H(t)=\Theta_H(t)-\chi(t)P(t),\qquad
 \int_0^1 t^j V_H(t)\,dt=0\quad(0\le j<n).
\]
The matrix of moments $\left(\int_0^1t^{i+j}\chi(t)\,dt\right)_{i,j<n}$
is positive definite. The coefficients and $C^2$ norm of the correction
are bounded in terms of $h,n$, uniformly in $\tau$, since $\|\Theta_H\|_\infty$
is bounded. The endpoint decay and upper second-difference estimates
of the previous construction persist. For the lower second difference
on a $B$-adic cell of length $d$, the smooth correction contributes at
most $C_{h,n}d^2$. Choose $d_0>0$ so that $C_{h,n}d_0^{1-h}\le1/2$.
Each interval of length $s\le1$ contains a cell with
$d\le\min(s/2,d_0)$ and $d\ge c_{h,n}s$, by taking the first mesh
below $\min(s/2,d_0)$. The absolute second difference there is at
least $d^H/2$ since $2-H\ge1-h$. Thus the lower estimate persists as
well, with a constant depending only on $h,n$.

Fill each gap $(a,a+\ell)$ of $K_p$ with $\ell^H V_H((x-a)/\ell)$,
and set the resulting primitive $V$ equal to zero elsewhere. For $\tau>0$
the proof of Proposition~\ref{prop:rlmodel}, from the uniform input bound
through the single-gap lower bound, applies to $F=D^\tau V$ because
those estimates use the second differences and endpoint decay, and
allow either sign inside a gap. For $\tau=0$ take $F=V$. In this
case $\Theta_h$ is $h$-H\"older directly by summing
$CB^{-jh}\min(1,B^j|x-y|)$, and the smooth correction preserves this
estimate. Comparison through gap endpoints gives the bound across
gaps, and the lower second difference gives the single-gap oscillation
bound. In both cases a uniform positive rescaling gives
$f\in\mathcal F_h(b_{h,n}p^h)$ and $I_{0+}^\tau f$ is the same fixed
multiple of $V$.

If $x\in K_p$, every gap to the left of $x$ is a whole gap. On a whole
gap each integral of $(x-t)^{n-1}V(t)$ vanishes by the $n$ moment
identities after change of variables. Summation over gaps is legitimate
by boundedness and absolute integrability. Hence $I_{0+}^n V(x)=0$
throughout $K_p$. Taking $p=(\kappa/b_{h,n})^{1/h}$ for small $\kappa$
and using the dimension of $K_p$ proves the lower example. Only finitely
many $n$ occur when $\sigma\le S$.

For the lower-only assumption use the same moment correction with an
exponent $0<b<h$ in place of $h$ and the variable gaps $p_j=1/(4j^2)$
from Proposition~\ref{prop:sigma-lower-only}. The gapwise inverse and oscillation
estimates apply to this compact set, since their proofs up to the
single-gap bound use no constant deletion ratio. The interval
estimate in the proof of Proposition~\ref{prop:sigma-lower-only} gives a lower bound $c|I|^h$ for every interval $I$. Multiplication of the input by $m/c$ realizes any prescribed lower constant $m>0$.
The moment identities imply that the zero set contains this
positive-measure Cantor set.
\end{proof}


\begin{thebibliography}{99}
\bibitem{Anttila} R. Anttila, B. B\'ar\'any and A. K\"aenm\"aki,
Level sets of prevalent H\"older functions,
\emph{Proc. Amer. Math. Soc.} \textbf{153} (2025), 2023--2035.
\href{https://doi.org/10.1090/proc/17045}{doi:10.1090/proc/17045}.
\bibitem{BeliaevSmirnov} D. B. Beliaev and S. K. Smirnov,
On dimension of porous measures,
\emph{Math. Ann.} \textbf{323} (2002), 123--141.
\href{https://doi.org/10.1007/s002080100299}{doi:10.1007/s002080100299}.
\bibitem{Carbotti} A. Carbotti and G. E. Comi,
A note on Riemann--Liouville fractional Sobolev spaces,
\emph{Commun. Pure Appl. Anal.} \textbf{20} (2021), 17--54.
\href{https://doi.org/10.3934/cpaa.2020255}{doi:10.3934/cpaa.2020255}.
\bibitem{EsmayliHajlasz} B. Esmayli and P. Haj{\l}asz,
The coarea inequality,
\emph{Ann. Fenn. Math.} \textbf{46} (2021), 965--991.
\href{https://doi.org/10.5186/aasfm.2021.4654}{doi:10.5186/aasfm.2021.4654}.
\bibitem{Esser} C. Esser and S. Seuret,
Prescription of Hausdorff dimension of level sets for H\"older continuous functions,
preprint (2026). \href{https://arxiv.org/abs/2612.26981}{arXiv:2612.26981}.
\bibitem{KoskelaRohde} P. Koskela and S. Rohde,
Hausdorff dimension and mean porosity,
\emph{Math. Ann.} \textbf{309} (1997), 593--609.
\href{https://doi.org/10.1007/s002080050129}{doi:10.1007/s002080050129}.
\bibitem{LiuLiang} P. Liu and Y. Liang,
Box dimension of Riemann--Liouville fractional integral of monofractal functions,
\emph{Commun. Nonlinear Sci. Numer. Simul.} \textbf{160} (2026), article 110005.
\href{https://doi.org/10.1016/j.cnsns.2026.110005}{doi:10.1016/j.cnsns.2026.110005}.
\bibitem{Mishura} Y. Mishura and A. Schied,
On (signed) Takagi--Landsberg functions: $p$th variation, maximum, and modulus of continuity,
\emph{J. Math. Anal. Appl.} \textbf{473} (2019), 258--272.
\href{https://doi.org/10.1016/j.jmaa.2018.12.047}{doi:10.1016/j.jmaa.2018.12.047}.
\bibitem{Nieminen} T. Nieminen,
\href{https://www.acadsci.fi/mathematica/Vol31/nieminen.pdf}{Generalized mean porosity and dimension},
\emph{Ann. Acad. Sci. Fenn. Math.} \textbf{31} (2006), 143--172.
\bibitem{Salli} A. Salli, On the Minkowski dimension of strongly porous fractal sets in $\mathbb R^n$,
\emph{Proc. London Math. Soc.} (3) \textbf{62} (1991), 353--372.
\href{https://doi.org/10.1112/plms/s3-62.2.353}{doi:10.1112/plms/s3-62.2.353}.
\bibitem{Shmerkin} P. Shmerkin, The dimension of weakly mean porous measures: a probabilistic approach,
\emph{Int. Math. Res. Not. IMRN} (2012), 2010--2033.
\href{https://doi.org/10.1093/imrn/rnr085}{doi:10.1093/imrn/rnr085}.
\bibitem{Tian} L. Tian and Y. Liang, Sharp box-dimension bounds for fractional integrals under unequal H\"older and anti-H\"older exponents,
preprint (2026). \href{https://arxiv.org/abs/2611.25647}{arXiv:2611.25647}.
\end{thebibliography}
\end{document}